\documentclass[12pt]{amsart}

\usepackage{amsmath}
\usepackage{amsfonts}
\usepackage{amssymb}
\usepackage{amscd}
\usepackage{graphicx}
\usepackage[abbrev,alphabetic]{amsrefs}
\RequirePackage[dvipsnames,usenames]{color}
\usepackage{soul,xcolor}
\setstcolor{red}
\usepackage{stmaryrd}
\usepackage{mathtools}
\usepackage{booktabs}
\usepackage{multirow}
\newtagform{tiny}{\tiny(}{)}

\usepackage{mathtools}
\usepackage{hyperref}
\usepackage[margin=1.25in]{geometry}

\usepackage{amsthm}
\usepackage{comment}
\usepackage[all,cmtip]{xy}
\usepackage{tikz-cd}
\usetikzlibrary{cd}

\usepackage[all]{xy}

\makeatletter
\def\@tocline#1#2#3#4#5#6#7{\relax
  \ifnum #1>\c@tocdepth 
  \else
    \par \addpenalty\@secpenalty\addvspace{#2}%
    \begingroup \hyphenpenalty\@M
    \@ifempty{#4}{%
      \@tempdima\csname r@tocindent\number#1\endcsname\relax
    }{%
      \@tempdima#4\relax
    }%
    \parindent\z@ \leftskip#3\relax \advance\leftskip\@tempdima\relax
    \rightskip\@pnumwidth plus4em \parfillskip-\@pnumwidth
    #5\leavevmode\hskip-\@tempdima
      \ifcase #1
       \or\or \hskip 1em \or \hskip 2em \else \hskip 3em \fi%
      #6\nobreak\relax
    \hfill\hbox to\@pnumwidth{\@tocpagenum{#7}}\par
    \nobreak
    \endgroup
  \fi}
\makeatother

\newsavebox{\pullback}
\sbox\pullback{%
\begin{tikzpicture}%
\draw (0,0) -- (1ex,0ex);%
\draw (1ex,0ex) -- (1ex,1ex);%
\end{tikzpicture}}

\newsavebox{\pullbackdl}
\sbox\pullbackdl{%
\begin{tikzpicture}%
\draw (-1ex,0ex) -- (0ex,0ex);%
\draw (0ex,-1ex) -- (0ex,0ex);%
\end{tikzpicture}}

\newsavebox{\pushoutdr}
\sbox\pushoutdr{%
\begin{tikzpicture}%
\draw (-1ex,-1ex) -- (-1ex,0ex);%
\draw (-1ex,0ex) -- (0ex,0ex);%
\end{tikzpicture}}

\newcommand{\Z}{\mathbb{Z}}

\newcommand{\m}{\mathfrak{m}}
\newcommand{\n}{\mathfrak{n}}
\newcommand{\fp}{\mathfrak{p}}
\newcommand{\fq}{\mathfrak{q}}

\DeclareMathOperator{\Spec}{Spec}

\theoremstyle{plain}
\newtheorem{theorem}{Theorem}[section]
\newtheorem{thm}[theorem]{Theorem}

\newtheorem{prop}[theorem]{Proposition}
\newtheorem{lemma}[theorem]{Lemma}

\newtheorem{claim}[theorem]{Claim}
\newtheorem*{claim*}{Claim}
\newtheorem{step}{Step}

\newtheorem{theoremA}{Theorem}

\newtheorem*{theoremB}{Theorem B}

\theoremstyle{definition}

\newtheorem*{setup*}{Setup}

\theoremstyle{remark}
\newtheorem{remark}[theorem]{Remark}

\theoremstyle{plain}

\newenvironment{claimproof}
    {\begin{proof} }
    {\end{proof}}



\numberwithin{equation}{section}

\title[A Kunz-type theorem for quasi-$F$-singularities]
{A Kunz-type theorem for quasi-$F$-singularities}

\author{Myeonhu Kim}
\address{Princeton University, Department of Mathematics, Fine Hall, Washington Road, Princeton, 08544, USA}
\email{myeonhuk@princeton.edu}

\begin{document}

\begin{abstract}
We characterize regularity of an $F$-finite Noetherian ring using the Witt Frobenius, proving an analogue and generalization of Kunz's theorem.
\end{abstract}

\keywords{Kunz's theorem, Witt rings, quasi-$F$-singularities}
\maketitle

\setcounter{tocdepth}{2}

\tableofcontents

\section{Introduction}

The Frobenius map $F: R \rightarrow F_{*}R$ on a prime characteristic ring $R$ carries substantial information about its singularities. Imposing conditions on the Frobenius, such as splitting properties or injectivity on local cohomology, gives various classes of singularities known as $F$-singularities. The theory of $F$-singularities has provided powerful tools in algebraic geometry, particularly through its connections with singularities in birational geometry.

The most foundational result underlying this theory is the following theorem of Kunz:

\begin{thm}[{\cite[Theorem 2.1]{Kunz1969}}]\label{Kunz}
    Let $R$ be a Noetherian ring of prime characteristic $p$. The following are equivalent:
    \begin{enumerate}
        \item $R$ is regular;
        \item The $R$-module $F^e_{*}R$ is flat for every $e \geq 1$;
        \item The $R$-module $F^e_{*}R$ is flat for some $e \geq 1$.
    \end{enumerate}
\end{thm}
\noindent In particular, if $(R, \m)$ is an $F$-finite Noetherian local ring, then $R$ is regular if and only if $F_{*}R$ is a finite free $R$-module.

The $F$-singularity conditions can be viewed as weakenings of the flatness condition in Kunz's theorem.\footnote{For example, $R$ is $F$-split if $F: R \rightarrow F_{*}R$ splits as a map of $R$-modules. Suppose that $(R, \m)$ is $F$-finite and local. If $F_{*}R$ is a finite free $R$-module, then $F_{*}1$ can be extended to an $R$-basis of $F_{*}R$ since $F_{*}1 \notin \m F_{*}R$. Therefore, there exists an $R$-module map $F_{*}R \rightarrow R$ sending $F_{*}1$ to $1$. We also note that the $F$-pure condition (equivalent to $F$-split in the $F$-finite case) was originally introduced by Hochster--Roberts in their study of invariant rings (\cite{HochsterRoberts1974, HochsterRoberts1976}), not explicitly as a weakening of the flatness condition in Kunz's theorem.} In this sense, Kunz's theorem provides a conceptual foundation for the theory of $F$-singularities: regularity is characterized by a property of the Frobenius, while weaker conditions on the same map give rise to broader classes of singularities. It is therefore natural to seek analogous characterizations of regularity in other singularity theories.

Recently, a new theory of singularities, called \emph{quasi-$F$-singularities}, has emerged. The origin of the theory comes from \cite{Yobuko2019}, which defines the concept of quasi-Frobenius splittings to study the liftability of Calabi-Yau varieties. Concretely, let $R$ be a Noetherian ring of prime characteristic and $n \geq 1$. $R$ is said to be \emph{$n$-quasi-$F$-split} if there exists a map of $W_n(R)$-modules $F_{*}W_n(R) \rightarrow R$ such that the diagram \[ \begin{tikzcd} W_n(R) \arrow[r, "F"] \arrow[d, "\mathbf{R}^{n-1}"'] & F_{*}W_n(R) \arrow[ld, dashed] \\ R \end{tikzcd} \] commutes. Here $W_n(R)$ denotes the ring of Witt vectors of length $n$, the horizontal map is the Witt Frobenius, and the vertical map is the restriction. For $n = 1$, this recovers the $F$-split condition.

However, an analogue of Kunz's theorem for the Witt Frobenius has not been formulated. More precisely, it is natural to ask what flatness condition associated with the Witt Frobenius characterizes regularity in a way that quasi-$F$-singularity conditions arise as weakenings of that condition. The following main result of this paper provides such a characterization.

\begin{theoremA}[Theorem~\ref{thm:main}]\label{TheoremA}
    Let $R$ be an $F$-finite Noetherian ring of prime characteristic $p$ and dimension $d$, and let $n \geq 1$. For each $e \geq 1$, set \[ P^e_{R, n} :=  F^e_{*}W_n(R) \big/ pF^e_{*}W_n(R) \] regarded as an $R$-module via its $W_n(R)$-module structure. The following are equivalent:
    \begin{enumerate}
        \item $R$ is regular;
        \item The $R$-module $P^e_{R, n}$ is flat for every $e \geq 1$;
        \item The $R$-module $P^e_{R, n}$ is flat for some $e \geq 1$.
    \end{enumerate}
\end{theoremA}

\noindent In particular, if $(R, \m)$ is an $F$-finite Noetherian local ring, $R$ is regular if and only if $P^1_{R, n} = F_{*}W_n(R) / pF_{*}W_n(R)$ is finite free as an $R$-module.

\begin{remark}\label{regularimpliesquasi1}
    We check that the condition that $P^1_{R, n}$ is flat implies the $n$-quasi-$F$-split condition. Recall from \cite[Section~2.3]{KawakamiTakamatsuTanakaWitaszekYobukoYoshikawa2025} that we have a pushout square of $W_n(R)$-modules \[ \begin{tikzcd} W_n(R) \arrow[r, "F"] \arrow[d, "\mathbf{R}^{n-1}"'] & F_{*}W_n(R) \arrow[d] \\ R \arrow[r, "\Phi_{R, n}"'] & P^1_{R, n} \arrow[ul, phantom, very near start, "\ulcorner"] \end{tikzcd} \] where $\Phi_{R, n}(1) = \overline{F_{*}[1]}$, and that $R$ is $n$-quasi-$F$-split if and only if $\Phi_{R, n}$ splits as a map of $R$-modules.  If $P^1_{R, n}$ is a finite free $R$-module, then there exists a $R$-module map $P^1_{R, n} \rightarrow R$ such that $\overline{F_{*}[1]} \mapsto 1$ since $\overline{F_{*}[1]} \notin \m P^1_{R, n}$. Thus, Theorem~\ref{TheoremA} provides a regularity criteria underlying quasi-$F$-singularities, just like Kunz's theorem does for classical $F$-singularities.
\end{remark}

The main difficulty in proving Theorem~\ref{TheoremA} is that the statement doesn't provide a setting where a ring map with the flatness condition can be iterated. In classical Kunz's theorem (Theorem~\ref{Kunz}), flatness of $F^e_{*}R$ for some $e \geq 1$ implies flatness of $F^{ef}_{*}R$ for every $f \geq 1$ by iterating the Frobenius. This allows one to make asymptotic arguments involving Lech-independent elements. However, the flatness of $P^e_{R, n}$ does not yield an analogous argument.

Our idea of the proof is to reduce to the complete local case and write $R \cong k[[X_1, \ldots, X_v]] / I$, where $v$ is the minimal number of generators of $\m$ and $k \hookrightarrow R$ is a suitably chosen coefficient field. We then prove $I \subseteq \left ( X_1^{p^{ef}}, \cdots, X_v^{p^{ef}} \right )$ for every $f \geq 0$ by induction on $f$. It follows that $I = (0)$, and hence that $R$ is regular.

We also formulate the corresponding theorem using lengths, which generalizes \cite[Theorem 3.3]{Kunz1969}. The inequality part of the result served as motivation to the author's forthcoming work in generalizing Hilbert--Kunz multiplicity and other numerical invariants to the setting of Witt rings and quasi-$F$-singularities.

\begin{theoremB}[Theorem~\ref{thm:length}]
    Let $(R, \m, k)$ be a Noetherian local ring of prime characteristic $p$ and dimension $d$ such that $k$ is $F$-finite, and let $n \geq 1$. For each $e \geq 1$, \[ \ell_{W_n(R)}\!\left( W_n(R)/\m_n^{[p^e]} \right) \geq [k:k^p]^{\,n-1}p^{(e+n-1)d} \] where $\m_n$ denotes the maximal ideal of $W_n(R)$. Moreover, the following are equivalent:
    \begin{enumerate}
        \item $R$ is regular;
        \item Equality holds for every $e \geq 1$;
        \item Equality holds for some $e \geq 1$.
    \end{enumerate}
\end{theoremB}

\noindent \textbf{Acknowledgements.} The author thanks his Ph.D. advisor Jakub Witaszek for suggesting to think about the analogue of Kunz's theorem for quasi-$F$-singularities. The author also thanks him for helpful conversations in mathematics and suggestions on the manuscript. \\

\noindent \textbf{AI Disclosure.} The author became aware of the reference \cite{AvramovHochsterIyengarYao2012} when he used ChatGPT 5.4 Thinking to search for different proofs and generalizations of Kunz's theorem. The main result of that reference was not used in the proofs of the main theorems, but it does give a short proof of the implication $(3) \Rightarrow (1)$ of Theorem~\ref{thm:main} in the $e > 1$ case (Remark~\ref{easyproof}). All mathematical ideas, results, and proofs, as well as the exposition of the material, are the author's own. The author takes full responsibility for the content of the manuscript.

\section{Preliminaries}

\subsection{Notation}

In this subsection, we summarize the notation used in the paper.

\begin{enumerate}
    \item Throughout the paper, $p$ is a prime number.
    \item All rings are assumed to be commutative with unity.
    \item A ring $R$ is of characteristic $p$ if $R$ is nonzero and $p = 0$ in $R$.
    \item For a ring $R$ of characteristic $p$, we denote $W_n(R)$ as the truncated Witt ring of $R$ of length $n$.\footnote{The truncated Witt ring $W_n(R)$ is defined for rings $R$ of arbitrary characteristic. Outside Section~\ref{subsection:Wittvectors}, however, we only consider Witt rings over rings of characteristic $p$.} For an ideal $I \subseteq R$, we write $W_n(I) = \operatorname{Ker}(W_n(R) \rightarrow W_n(R/I))$. This ideal consists of elements of $W_n(R)$ whose coordinates are elements of $I$. For a prime ideal $\fp \in \operatorname{Spec}(R)$, we denote $\fp_n \in \operatorname{Spec}(W_n(R))$ as $\left ( \mathbf{R}^{n-1} \right )^{-1}(\fp)$, where $\mathbf{R}^{n-1}: W_n(R) \rightarrow R$ is the restriction to zeroth coordinate. The prime ideal $\fp_n$ consists of elements of $W_n(R)$ whose zeroth coordinate is in $\fp$. In particular, when $(R, \m)$ is local, then $W_n(R)$ is local with maximal ideal $\m_n$.
    \item Both ordinary Frobenius $R \rightarrow R$ and the Witt Frobenius $W_n(R) \rightarrow W_n(R)$ are denoted by $F$. The $e$-iterates of the maps are denoted by $F^e$.
    \item For an ideal $I \subseteq W_n(R)$, we denote $I^{[p^e]}$ as the extension ideal of $I$ with respect to $F^e: W_n(R) \rightarrow W_n(R)$.
    \item For each ring $R$ and an $R$-module $M$, $\ell_R(M)$ is the length of $M$ as an $R$-module. We denote $\ell(R)$ as the length of $R$ as a module over itself. If $M$ is finite, $\mu_R(M)$ is the minimal number of generators of $M$.
\end{enumerate}

\subsubsection{Frobenius pushforward modules}

For a $W_n(R)$-module $M$ and $e \geq 0$, the $W_n(R)$-module $F^e_{*}M$ denotes $M$ with the $W_n(R)$-module structure given by restriction of scalars with respect to $F^e: W_n(R) \rightarrow W_n(R)$. In other words, $F^e_{*}M$ is an $W_n(R)$-module whose underlying abelian group is $M$ and the scalar multiplication is given by $\alpha \cdot x = F^e(\alpha)x$ for $\alpha \in W_n(R)$ and $x \in M$. We write elements of $F^e_{*}M$ as $F^e_{*}x$ for $x \in M$ to distinguish them from elements of $M$. If $M$ is an $W_n(R)$-algebra, we denote $F^e_{*}M$ as the $W_n(R)$-algebra with the same underlying ring $M$ with base map $W_n(R) \xrightarrow{F^e} W_n(R) \rightarrow M$.

For $e_1, e_2 \geq 0$, we have $F^{e_1}_{*}F^{e_2}_{*}M = F^{e_1 + e_2}_{*}M$. For an ideal $I \subseteq W_n(R)$, we have $IF^e_{*}M = F^e_{*}(I^{[p^e]}M)$. If $\phi: M_1 \rightarrow M_2$ is a homomorphism of $W_n(R)$-modules, $F^e_{*}\phi: F^e_{*}M_1 \rightarrow F^e_{*}M_2$ defined by $F^e_{*}x \mapsto F^e_{*}\phi(x)$ is also a homomorphism of $W_n(R)$-modules.

For $0 \leq f \leq e$, there is also a natural $F^f_{*}W_n(R)$-module structure on $F^e_{*}M$, whose scalar multiplication is given by $F^f_{*}\alpha \cdot F^e_{*}x = F^e_{*}(F^{e-f}(\alpha)x)$. More generally, given $0 \leq f \leq e$, a ring homomorphism $R \rightarrow S$, and $1 \leq n \leq m$, any $F^e_{*}W_n(S)$-module can be regarded as an $F^f_{*}W_m(R)$-module via restriction of scalars along the natural map $F^f_{*}W_m(R) \rightarrow F^e_{*}W_n(S)$ obtained by composing the Witt Frobenius $F^{e-f}$, the homomorphism of Witt rings induced by $R \rightarrow S$, and the restriction map $\mathbf{R}^{m-n}$ of Witt rings, in any order. So there is no ambiguity of notation when working with any possible induced module structures, and these restriction-of-scalars constructions are also compatible with compositions.

\subsection{Lengths and Frobenius degrees}

The following elementary lemmas on lengths will be used repeatedly in the proofs of the main theorems, often without mention.

\begin{lemma}\label{lengthlemma1}
    Let $k \rightarrow (A, \m)$ be a local $k$-algebra such that $k \rightarrow A/\m$ is an isomorphism. For any $A$-module $M$ of finite length, $\ell_A(M) = \operatorname{dim}_k M$.
\end{lemma}
\begin{proof}
    Every factor of a composition series of $M$ is isomorphic to $k$. The result follows.
\end{proof}

\begin{lemma}\label{lengthlemma2}
    Let $(A, \m, k) \rightarrow (B, \n, l)$ be a local map of local rings such that $[l:k] < \infty$. For any $B$-module $N$ of finite length, $\ell_A(N) = [l:k] \cdot \ell_B(N)$. \\
    In particular, if $(R, \m, k)$ is a local ring of characteristic $p$ with $[k:k^p] = p^{\gamma}$, then for any $W_n(R)$-module $M$ of finite length and $e \geq 0$, we have $\ell_{W_n(R)}(F^e_{*}M) = p^{e\gamma}\ell_{W_n(R)}(M)$.
\end{lemma}
\begin{proof}
    Every factor of a composition series of $N$ (as a $B$-module) is isomorphic to $l$, which has length $[l:k]$ as an $A$-module. The second statement follows from the first, since the map of residue fields of the $e$-iterate Witt Frobenius $F^e: W_n(R) \rightarrow F^e_{*}W_n(R)$ is $F^e: k \rightarrow F^e_{*}k$.
\end{proof}

We also note the following standard formula on degrees of Frobenius on residue fields.

\begin{lemma}[{\cite[Chapter~8, Proposition~1.11]{SchwedeSmith2026}}]\label{Frobeniusdegreeonfields}
    Let $R$ be an $F$-finite Noetherian ring of characteristic $p$. For $\fp, \fq \in \operatorname{Spec}(R)$ with $\fp \subseteq \fq$, \[ \left [ \operatorname{Frac}(R/\fq):\operatorname{Frac}(R/\fq)^{p} \right ] = p^{\operatorname{ht}(\fq/\fp)}\left [ \operatorname{Frac}(R/\fp):\operatorname{Frac}(R/\fp)^{p} \right ]. \] In particular, if $(R, \m, k)$ is a local domain of dimension $d$, \[ \left [ \operatorname{Frac}(R) : \operatorname{Frac}(R)^p \right ] = p^d [k:k^p]. \]
\end{lemma}

\subsection{Witt vectors}\label{subsection:Wittvectors}

Here we review the basic properties of and notions associated with the ring of $p$-typical Witt vectors, abbreviated as \emph{Witt ring} throughout the paper. The reader may consult, for example, \cite[Chapter~IX, \S~1]{Bourbaki2006}.

\subsubsection{Definitions and indexing}

To define Witt rings, we first need the following auxiliary result.

\begin{theorem}
    For each $m \geq 0$, let \[ w_m(X_0, \ldots, X_m) = \sum_{i=0}^m p^ix_i^{p^{m-i}} \in \Z[X_0, \ldots, X_m]. \] There exist unique integer coefficient polynomials \[ S_m, P_m \in \Z[X_0, \ldots, X_m, Y_0, \ldots, Y_m] \qquad (m \geq 0) \] such that
    \begin{align*}
        w_m(S_0, \ldots, S_m) &= w_m(X_0, \ldots, X_m) + w_m(Y_0, \ldots, Y_m), \\
        w_m(P_0, \ldots, P_m) &= w_m(X_0, \ldots, X_m)w_m(Y_0, \ldots, Y_m).
    \end{align*}
\end{theorem}

\noindent For example,
\begin{align*}
    S_0 &= X_0+Y_0, \qquad P_0 = X_0Y_0,\\
    S_1 &= X_1 + Y_1 - \sum_{i=1}^{p-1} \frac{1}{p}\binom{p}{i} X_0^iY_0^{p-i}, \\
    P_1 &= X_0^pY_1 + Y_0^pX_1 + pX_1Y_1.
\end{align*}

For any ring $R$, the truncated Witt ring $W_n(R)$ of length $n$ has underlying set $R^n$, with addition and multiplication defined as 
\begin{align*}
    (a_0, \ldots, a_{n-1}) + (b_0, \ldots, b_{n-1}) &= \left (S_0(a_0, b_0), \ldots, S_{n-1}(a_0, \ldots, a_{n-1}, b_0, \ldots, b_{n-1}) \right ), \\
    (a_0, \ldots, a_{n-1})(b_0, \ldots, b_{n-1}) &= \left ( P_0(a_0, b_0), \ldots, P_{n-1}(a_0, \ldots, a_{n-1}, b_0, \ldots, b_{n-1}) \right ).
\end{align*}
The full Witt ring $W(R)$ has underlying set $R^{\Z_{\geq0}}$, with ring operations similarly defined by $S_i$ and $P_i$ in the $i$th coordinate for each $i \geq 0$. We use the convention $W_0(R) = 0$.

We index the coordinates of Witt vectors starting at $0$. For example, the first two coordinates of any Witt vector $(x_0, x_1, \ldots, x_{n-1})$ of length $n \geq 2$ are the zeroth coordinate $x_0$ and the first coordinate $x_1$.

\subsubsection{Canonical maps}

Naturally, there are restriction maps \[ \mathbf{R}: W_n(R) \rightarrow W_{n-1}(R) \qquad ((r_0, \ldots, r_{n-1}) \mapsto (r_0, \ldots, r_{n-2})) \] which are surjective ring homomorphisms. In particular, the map $\mathbf{R}^{n-1}: W_n(R) \rightarrow R$, the restriction to zeroth coordinate, will be used frequently in our setting.

Any ring map $\phi: R \rightarrow S$ induces the map \[ W_n(\phi): W_n(R) \rightarrow W_n(S) \qquad ((r_0, \ldots, r_{n-1}) \mapsto (\phi(r_0), \ldots, \phi(r_{n-1})))\] which is also a ring homomorphism. Thus $W_n(-)$ is a functor on the category of rings.

Now assume $R$ is of characteristic $p$. There are two important canonical maps:
\begin{alignat*}{4}
&(\textrm{Frobenius}) && F: W_n(R) \rightarrow W_n(R) \qquad && (r_0, \ldots, r_{n-1}) \mapsto (r_0^p, \ldots, r_{n-1}^p),\\
&(\textrm{Verschiebung}) \quad  && V:  W_n(R) \rightarrow W_{n+1}(R) \qquad  && (r_0, \ldots, r_{n-1}) \mapsto (0, r_0, \ldots, r_{n-1}).
\end{alignat*}

Here, $F: W_n(R) \rightarrow W_n(R)$ is a homomorphism of rings because it is precisely $W_n(F)$, the map induced by the ordinary Frobenius ring map $F: R \rightarrow R$. The map $V$ is a homomorphism of abelian groups. Both $F$ and $V$ commute with $\mathbf{R}$. We abuse notation and identify maps with compositions with suitable powers of $\mathbf{R}$ whenever necessary.

The maps $F$ and $V$ have the properties \begin{equation}\label{FVproperties} FV = VF = p, \qquad V^i(\alpha)V^j(\beta) = V^{i+j}(F^j(\alpha)F^i(\beta)). \end{equation} Hence, multiplication by $p$ on $W_n(R)$ is precisely \[ (r_0, \ldots, r_{n-1}) \mapsto (0, r_0^p, \ldots, r_{n-2}^p). \] In particular, $p = V[1] = (0, 1, 0, \cdots, 0)$.

The ideal $N := \operatorname{Ker}(\mathbf{R}^{n-1}) = VW_{n-1}(R)$ satisfies $N^n=0$ by the second property of \eqref{FVproperties}. Thus, $\mathbf{R}^{n-1}: W_n(R) \rightarrow R$ induces a homeomorphism \[ \operatorname{Spec}(R) \xrightarrow{\sim} \operatorname{Spec}(W_n(R)) \qquad (\mathfrak{p} \mapsto \fp_n) \] of topological spaces.

\subsubsection{A short exact sequence}

Again, assume $R$ is of characteristic $p$. We also have the short exact sequence of $W_n(R)$-modules \begin{equation}\label{WittringSES} 0 \rightarrow F_{*}W_{n-1}(R) \xrightarrow{V} W_n(R) \xrightarrow{\mathbf{R}^{n-1}} R \rightarrow 0. \end{equation} Note that the Frobenius pushforward $F_{*}$ on $W_{n-1}R$ is necessary to make the map $V: F_{*}W_{n-1}(R) \rightarrow W_n(R)$ a homomorphism of $W_n(R)$-modules.

\subsubsection{Teichm\"uller lifts}

The \emph{Teichm\"uller lift} of $r \in R$ is the element $[r] := (r, 0, \cdots, 0)$ of $W_n(R)$. We have $[1] = 1$ and $[rs] = [r][s]$, and therefore $[-]: R \rightarrow W_n(R)$ is a canonical multiplicative section of $\mathbf{R}^{n-1}: W_n(R) \rightarrow R$. We also note that any element $(r_0, r_1, \ldots, r_{n-1}) \in W_n(R)$ has the canonical expansion $[r_0] + V[r_1] + \cdots + V^{n-1}[r_{n-1}]$. Multiplication by a Teichm\"uller lift is given by \[ [s] \cdot (r_0, r_1, \ldots, r_{n-1}) = (sr_0, s^pr_1, \ldots, s^{p^{n-1}}r_{n-1}). \] The first two coordinates of the sum of Teichm\"uller lifts are \begin{equation}\label{Teichmullersum} [r_1] + \cdots + [r_m] = \left ( r_1 + \cdots + r_m, C(r_1, \ldots, r_m), \ldots \right ) \end{equation} where \[ C(X_1, \ldots, X_m) := \frac{\sum_{i=1}^m X_i^p - \left ( \sum_{i=1}^m X_i \right )^p}{p} \in \Z[X_1, \ldots, X_m]. \]

\subsubsection{Properties}

In this section, we list and prove some properties of Witt rings.

If $R$ is Noetherian and $F$-finite of characteristic $p$, the corresponding finiteness properties extend to Witt rings.

\begin{lemma}[{\cite[Proposition~A.4]{LangerZink2004}}]\label{WittringisNoetherian}
    If $R$ is an $F$-finite Noetherian ring of characteristic $p$, the Witt ring $W_n(R)$ is Noetherian.
\end{lemma}

\begin{lemma}[{\cite[Lemma~2.4]{KawakamiTakamatsuYoshikawa2025}}]\label{Wittringfiniteness}
    If $R$ is an $F$-finite Noetherian ring of characteristic $p$, the Witt Frobenius $F: W_n(R) \rightarrow W_n(R)$ is a module-finite ring map.
\end{lemma}

We also establish properties of Witt rings concerning localization and completion. We formulate them in their natural generality, which is often more than what is necessary for our purposes.

\begin{lemma}\label{WittringLocalization}
    Let $R$ be a ring of characteristic $p$, and $S \subseteq R$, $T \subseteq W_n(R)$ be multiplicatively closed subsets such that $\mathbf{R}^{n-1}(T) = S$. Then there exists a canonical isomorphism \[ T^{-1}W_n(R) \xrightarrow{\cong} W_n(S^{-1}R) \] of $W_n(R)$-algebras. In particular, $W_n(R)_{\fp_n} \cong W_n(R_{\fp})$ for every $\fp \in \Spec(R)$.
\end{lemma}
\begin{proof}
    Since $\mathbf{R}^{n-1}: W_n(R) \rightarrow R$ is a surjective ring map with nilpotent kernel, an element of $W_n(R)$ is a unit if and only if its zeroth coordinate is a unit. Hence $W_n(R) \rightarrow W_n(S^{-1}R)$ sends elements of $T$ to units and induces the map $\phi: T^{-1}W_n(R) \rightarrow W_n(S^{-1}R)$.
    
    We first note that if $s \in S$, then $[s]$ is a unit in $T^{-1}W_n(R)$. Indeed, there exists $t \in T$ such that $\mathbf{R}^{n-1}(t) = s$, so $[s]$ is the sum of the unit $t$ and the nilpotent element $[s] - t$.
    
    If $\alpha \in W_n(R)$ maps to $0 \in W_n(S^{-1}R)$, one can choose $s \in S$ that annihilates all the coordinates of $\alpha$, and so $[s]\alpha = 0$. Therefore $\alpha = 0$ in $T^{-1}W_n(R)$, and $\phi$ is injective.
    
    Given $\beta = (b_0, \ldots, b_{n-1}) \in W_n(S^{-1}R)$, one can choose $s \in S$ so that $b_i = a_i s^{-p^i}$ for some $a_i \in R$. Then $\beta = \phi((a_0, \ldots, a_{n-1})[s]^{-1})$, so $\phi$ is surjective.
\end{proof}

The second statement of the following lemma is a generalization of \cite[Chapter~1, Lemma~1.14]{SchwedeSmith2026}.

\begin{lemma}\label{WittringCompletion}
    Let $R$ be a ring of characteristic $p$ and $J \subseteq W_n(R)$ be an ideal such that $I := JR$ is a finitely generated ideal of $R$. Let $\widehat{R}$ be the $I$-adic completion of $R$, and $(-)^{\wedge}$ be the $J$-adic completion of $W_n(R)$-modules. There exists a canonical isomorphism \[ W_n(\widehat{R}) \cong W_n(R)^{\wedge} \] of $W_n(R)$-algebras. Equivalently, the map $W_n(R) \rightarrow W_n(\widehat{R})$ is the $J$-adic completion.
    Moreover, for any $W_n(R)$-module $M$ and $e \geq 1$, there exists a canonical isomorphism \[ (F^e_{*}M)^{\wedge} \cong F^e_{*}M^{\wedge} \] of $W_n(\widehat{R}) \cong W_n(R)^{\wedge}$-modules.
\end{lemma}

Before giving a proof, we first prove the following fact about universal polynomials governing Witt vector multiplication.

\begin{claim}\label{universalpolynomialproperty}
    Let $X_{i, j} \; (1 \leq i \leq N, j \in \Z_{\geq 0})$ be indeterminates, and let $\left \{ \Phi_m \right \}_{m \geq 0}$ be the sequence of polynomials in $\Z[X_{i, j}]$ such that \[ \prod_{i=1}^N (X_{i, 0}, X_{i, 1}, X_{i, 2}, \ldots) = (\Phi_0, \Phi_1, \Phi_2, \ldots) \] where the product uses multiplication of Witt vectors. For each $0 \leq m \leq N-1$, there exist $\Psi_m, \rho_m \in \Z[X_{i, j}]$ such that $\Phi_m = p \cdot \Psi_m + \rho_m$ and every monomial appearing in $\rho_m$ is divisible by a product of $N-m$ distinct variables among $X_{1, 0}, \ldots, X_{N, 0}$.
\end{claim}
\begin{claimproof}
    We use induction on $m$. The $m = 0$ case is immediate since $\Phi_0 = X_{1, 0} \cdots X_{N, 0}$, and we can take $\Psi_0 = 0$ and $\rho_0 = X_{1, 0} \cdots X_{N, 0}$.
    Assume $m \geq 1$. By definition of Witt vector multiplication and induction hypothesis, we have
    \begin{equation}\label{productofghostcomponents}
    \begin{aligned}
        \prod_{i=1}^N \left ( X_{i, 0}^{p^m} + pX_{i, 1}^{p^{m-1}} + \cdots + p^mX_{i, m} \right ) &= \Phi_0^{p^m} + p\Phi_1^{p^{m-1}} + \cdots + p^m\Phi_m \\ &= \sum_{\ell=0}^{m-1} p^{\ell} \left ( p \cdot \Psi_{\ell} + \rho_{\ell} \right )^{p^{m-\ell}} + p^m\Phi_m.
    \end{aligned}
    \end{equation}
    It suffices to show that every monomial not divisible by a product of $N-m$ distinct variables among $X_{1,0}, \ldots, X_{N,0}$ appears with coefficients divisible by $p^{m+1}$ in the left-hand side of \eqref{productofghostcomponents} and each of $p^{\ell} \left ( p \cdot \Psi_{\ell} + \rho_{\ell} \right )^{p^{m-\ell}}$ for $0 \leq \ell \leq m-1$. For the left-hand side of \eqref{productofghostcomponents}, any such monomial arises from choosing a term divisible by $p$ in at least $m+1$ factors in the product. Next, we have \[ p^{\ell}(p\Psi_{\ell} + \rho_{\ell})^{p^{m-\ell}} \equiv p^{\ell}\rho_{\ell}^{p^{m-\ell}} \pmod{p^{m+1}}, \] and every monomial of $\rho_{\ell}^{p^{m-\ell}}$ is divisible by a product of at least $N-\ell > N-m$ distinct variables among $X_{1,0}, \ldots, X_{N,0}$.
\end{claimproof}

We will also use the following claims in the proof of Lemma~\ref{WittringCompletion}.

\begin{claim}\label{inclusionclaim}
    For any finitely many elements $y_1, \cdots, y_s \in R$, \[ W_n\left ( \left ( y_1^{p^{n-1}}, \ldots, y_s^{p^{n-1}} \right ) \right ) \subseteq \left ( [y_1], \ldots, [y_s] \right )W_n(R). \]
\end{claim}
\begin{claimproof}
    Starting from an element of the left-hand side, suppose that its first $i$ coordinates are zero where $0 \leq i \leq n-1$, and write its $i$th coordinate as $\sum_{t=1}^s c_t y_t^{p^{n-1}}$. Then, subtracting \[ \sum_{t=1}^s V^i\left [ c_t y_t^{p^{n-1}} \right ] = \sum_{t=1}^s [y_t]^{p^{n-1-i}} V^i[c_t] \in \left ( [y_1], \ldots, [y_s] \right )W_n(R) \] produces an element in the left-hand side whose first $i+1$ coordinates are zero. Repeating this procedure from $i = 0$ to $i = n-1$ shows that any element in the left-hand side can be expressed as a sum of elements in the right-hand side.
\end{claimproof}

\begin{claim}\label{somepowerisenough}
    Let $J_1, J_2 \subseteq W_n(R)$ be ideals such that $J_1R \subseteq J_2R$. Then $J_1^n \subseteq J_2$.
\end{claim}
\begin{claimproof}
    Recall that $N = \operatorname{Ker}(\mathbf{R}^{n-1})$ satisfies $N^n = 0$. The condition implies $J_1 \subseteq J_2 + N$, and therefore $J_1^n \subseteq (J_2 + N)^n \subseteq J_2$.
\end{claimproof}

\begin{proof}[Proof of Lemma~\ref{WittringCompletion}]
    Since Witt rings commute with limits, \[ W_n(\widehat{R}) \cong \varprojlim_{f \geq 1} W_n(R/I^f) \cong \varprojlim_{f \geq 1} W_n(R)/W_n(I^f) \] as $W_n(R)$-algebras. Therefore, to prove the first statement it suffices to show that the two decreasing systems of ideals $\left \{ W_n(I^f) \right \}_{f \geq 1}$ and $\left \{ J^g \right \}_{g \geq 1}$ are cofinal with respect to one another.
    For $f \geq 1$, we have $J^{f+n-1} \subseteq W_n(I^f)$. Indeed, by Claim~\ref{universalpolynomialproperty}, any product of $f+n-1$ elements in $J$ has all of its coordinates in $I^f$. For $g \geq 1$, let $I = (x_1, \ldots, x_j)$ and $a = (gnp^{n-1} - 1)j + 1 \geq 1$. Note that $[x_1^n], \ldots, [x_j^n] \in J$ by Claim~\ref{somepowerisenough}. Since $I^a \subseteq \left ( x_1^{gnp^{n-1}}, \ldots, x_j^{gnp^{n-1}} \right )$, \[ W_n(I^a) \subseteq W_n\left ( \left ( x_1^{gnp^{n-1}}, \ldots, x_j^{gnp^{n-1}} \right ) \right ) \subseteq \left ( [x_1^{gn}], \ldots, [x_j^{gn}] \right )W_n(R) \subseteq J^g \] where Claim~\ref{inclusionclaim} was used in the second inclusion. This proves $W_n(\widehat{R}) \cong W_n(R)^{\wedge}$.

    For the second statement, there are identities \[ (F^e_{*}M)^{\wedge} \cong \varprojlim_{f \geq 1} F^e_{*}M/J^fF^e_{*}M = \varprojlim_{f \geq 1} F^e_{*}M/F^e_{*}(J^f)^{[p^e]}M = \varprojlim_{f \geq 1} F^e_{*}M/F^e_{*}(J^{[p^e]})^fM \] and \[ F^e_{*}M^{\wedge} \cong \varprojlim_{g \geq 1} F^e_{*}M/F^e_{*}J^gM. \] We claim that some power of $J^{[p^e]}$ is contained in $J$, and vice versa. Since $J^{[p^e]}R = I^{[p^e]} \subseteq I$, we have $(J^{[p^e]})^n \subseteq J$ by Claim~\ref{somepowerisenough}. Conversely, $I^h \subseteq I^{[p^e]}$ for some $h \geq 1$, and so $J^{nh} \subseteq J^{[p^e]}$ again by Claim~\ref{somepowerisenough}. This proves that there exists a canonical isomorphism $(F^e_{*}M)^{\wedge} \cong F^e_{*}M^{\wedge}$ of $W_n(R)$-modules, and it is straightforward to check that the isomorphism is compatible with the $W_n(\widehat{R}) \cong W_n(R)^{\wedge}$-module structures.
\end{proof}

The following is a generalization of \cite[Chapter~1, Corollary~1.15]{SchwedeSmith2026}.

\begin{lemma}\label{WittringCompletionforF-finiteNoetherian}
    Let $R$ be an $F$-finite Noetherian ring of characteristic $p$, $I \subseteq R$ be an ideal, and $\widehat{R}$ be the $I$-adic completion of $R$. For every $e \geq 0$, the natural map \[ F^e_{*}W_n(R) \otimes_{W_n(R)} W_n(\widehat{R}) \rightarrow F^e_{*}W_n(\widehat{R}) \] is an isomorphism. Equivalently, the diagram \[ \begin{tikzcd} W_n(R) \arrow[r] \arrow[d, "F^e"'] & W_n(\widehat{R}) \arrow[d, "F^e"] \\ F^e_{*}W_n(R) \arrow[r] & F^e_{*}W_n(\widehat{R}) \end{tikzcd} \] is a pushout square of rings.
\end{lemma}
\begin{proof}
    By Lemmas~\ref{WittringisNoetherian} and \ref{Wittringfiniteness}, $W_n(R)$ is Noetherian and $F^e_{*}W_n(R)$ is a finite $W_n(R)$-module. Let $(-)^{\wedge}$ be the $\left ( \mathbf{R}^{n-1} \right )^{-1}(I)$-adic completion of $W_n(R)$-modules. Since completion of a finite module over a Noetherian ring is isomorphic to tensoring it with the completed ring, \[ F^e_{*}W_n(R) \otimes_{W_n(R)} W_n(\widehat{R}) \cong (F^e_{*}W_n(R))^{\wedge} \cong F^e_{*}W_n(\widehat{R}) \] where we used both statements of Lemmas~\ref{WittringCompletion}. It is straightforward to check that this isomorphism agrees with the map in the assertion.
\end{proof}

We also prove the following, which enables us to reduce to the $F$-finite case in the proof of Theorem~\ref{thm:length}.

\begin{lemma}\label{reductiontooltoF-finitecase}
    Let $(R, \m, k)$ be a Noetherian local ring of characteristic $p$ such that $k$ is $F$-finite, and $J$ be an $\m_n$-primary ideal of $W_n(R)$. Let $\widehat{R}$ be the completion of $R$ with respect to $\m$. Then the induced map $W_n(R) / J \rightarrow W_n(\widehat{R}) / JW_n(\widehat{R})$ is an isomorphism.
\end{lemma}

To prove Lemma~\ref{reductiontooltoF-finitecase}, we first prove the following lemmas.

\begin{lemma}\label{m_n-primaryidealonWittring}
    Let $(R, \m)$ be a Noetherian local ring of characteristic $p$. If $J$ is an $\m_n$-primary ideal of $W_n(R)$, there exists $c \geq 1$ such that $\m_n^c \subseteq J$.
\end{lemma}
\begin{proof}
    Pick a finite set of generators $x_1, \ldots, x_v$ of $\m$, and let $K = \left ( [x_1], \ldots, [x_v] \right )$. Since $K \subseteq \m_n = \sqrt{J}$ and $K$ is finitely generated, $K^a \subseteq J$ for some $a \geq 1$. Recall that $N = \operatorname{Ker}(\mathbf{R}^{n-1})$ satisfies $N^n = 0$. Since $\m_n = K + N$, we conclude $\m_n^{a+n-1} = (K + N)^{a+n-1} \subseteq K^a \subseteq J$.
\end{proof}

\begin{lemma}\label{m_nisfinitelygenerated}
    Let $(R, \m, k)$ be a Noetherian local ring of characteristic $p$ such that $k$ is $F$-finite. Then $\m_n$ is a finitely generated ideal of $W_n(R)$.
\end{lemma}
\begin{proof}
    We first note the following.
    \begin{claim}\label{sumclaim}
        For each $f \geq 0$, there exists a finite subset $S_f \subseteq R$ such that $R = \sum_{c \in S_f} R^{p^f}c + \m^{[p^f]}$.
    \end{claim}
    \begin{claimproof}
        We have \[ \ell_{R^{p^f}}(R/\m^{[p^f]}) = \ell_{R}(F^f_{*}(R/\m^{[p^f]})) = [k:k^p]^f\ell_{R}(R/\m^{[p^f]}) < \infty \] where the second equality follows by Lemma~\ref{lengthlemma2}. Thus $R/\m^{[p^f]}$ is a finite $R^{p^f}$-module, and the statement follows.
    \end{claimproof}
    Fix a finite set of generators $x_1, \ldots, x_v$ of $\m$. We claim the finite subset \[ \left \{ [x_1], \ldots, [x_v] \right \} \cup  \bigcup_{i=1}^{n-1}\left \{ V^i[c] \mid c \in S_i \right \} \] generates $\m_n$ as an ideal of $W_n(R)$. Let $I$ be the ideal of $W_n(R)$ generated by this subset. It suffices to show that for each $0 \leq i \leq n-1$ and $r \in R$, such that $r \in \m$ if $i = 0$, there exists an element of $I$ whose first $i$ coordinates are zero and $i$th coordinate is $r$. Indeed, starting from any element of $\m_n$, we can inductively subtract such elements finitely many times to make all of its coordinates zero.
    
    When $i = 0$ and $r \in \m$, let $r = \sum_{j=1}^v b_jx_j$ and then $\sum_{j=1}^v [b_j][x_j] \in I$ has $r$ as its zeroth coordinate. When $i > 0$, by Claim~\ref{sumclaim} we have \[ r = \sum_{c \in S_i} a_c^{p^i}c + \sum_{j=1}^v b_j x_j^{p^i} \] for some $a_c, b_j \in  R$. Then \[ \sum_{c \in S_i} [a_c]V^i[c] + \sum_{j=1}^v [x_j] V^i[b_j] \in I \] is the desired element.
\end{proof}

\begin{proof}[Proof of Lemma~\ref{reductiontooltoF-finitecase}]
    By Lemma~\ref{m_n-primaryidealonWittring}, we can pick $c \geq 1$ such that $\m_n^c \subseteq J$. By Lemma~\ref{WittringCompletion}, $W_n(R) \rightarrow W_n(\widehat{R})$ is the $\m_n$-adic completion, and $\m_n$ is a finitely generated ideal by Lemma~\ref{m_nisfinitelygenerated}. Hence, by \cite[Tag 05GG]{StacksProject}, the map $W_n(R)/\m_n^c \rightarrow W_n(\widehat{R})/\m_n^c W_n(\widehat{R})$ is an isomorphism. Since $W_n(R)/J \rightarrow W_n(\widehat{R})/JW_n(\widehat{R})$ is a base change of this isomorphism, it is also an isomorphism.
\end{proof}

\subsection{Lech-independent elements}

As in the classical proof of Kunz's theorem, we use Lech-independent elements which were introduced in \cite{Lech1964}. Here we list the definition and crucial lemmas. The reader can also refer to \cite[Tag 0EBU]{StacksProject} or \cite[Chapter~1, Section~2.1]{SchwedeSmith2026}.

A sequence $f_1, \ldots, f_r$ in a ring $R$ is \emph{Lech-independent} if $c_1f_1 + \cdots + c_rf_r = 0$ implies $c_1, \ldots, c_r \in (f_1, \ldots, f_r)$. Letting $I = (f_1, \ldots, f_r)$, one checks that the condition is equivalent to saying $I/I^2$ is a free $R/I$-module with basis $\overline{f_1}, \ldots, \overline{f_r}$. In particular, a minimal set of generators of the maximal ideal of a Noetherian local ring is Lech-independent.

\begin{lemma}[{\cite[Lemma~3]{Lech1964}}]\label{Lechlemma1}
    If $f_1, \ldots, f_{r-1}, f_rg_r$ are Lech-independent elements of a ring $R$, then $f_1, \ldots, f_{r-1}, f_r$ are Lech-independent.
\end{lemma}

\begin{lemma}[{\cite[Lemma~4]{Lech1964}}]\label{Lechlemma2}
    If $f_1, \ldots, f_{r-1}, f_rg_r$ are Lech-independent elements of a ring $R$, then \[ \ell_R \left ( R/(f_1, \ldots, f_{r-1}, f_rg_r \right)) = \ell_R \left ( R/(f_1, \ldots, f_{r-1}, f_r \right)) + \ell_R \left ( R/(f_1, \ldots, f_{r-1}, g_r \right)). \]
\end{lemma}

\begin{lemma}[{\cite[Tag~0EBZ]{StacksProject}}]\label{Lechlemma3}
    Let $\phi: R \rightarrow S$ be a flat ring map. If $f_1, \ldots, f_r$ are Lech-independent elements of $R$, then $\phi(f_1), \ldots, \phi(f_r)$ are Lech-independent elements of $S$.
\end{lemma}

\section{Proofs of the theorems}

\subsection{Regularity via flatness}

For $n, e \geq 1$, define the $W_n(R)$-algebras \[ \overline{W}_n(R) := W_n(R)/pW_n(R), \qquad P^e_{R, n} := F^e_{*}\overline{W}_n(R). \] The ideal of $W_n(R)$ generated by $F^e(\operatorname{Ker}(\mathbf{R}^{n-1}))$ is $pW_n(R)$. Indeed, $F^e(V[1]) = V[1] = p$, and $F^e(V\alpha) = pF^{e-1}(\alpha) \in pW_n(R)$ for every $\alpha \in W_{n-1}(R)$. Hence, there exists a pushout square \[ \begin{tikzcd} W_n(R) \arrow[r, "F^e"] \arrow[d, "\mathbf{R}^{n-1}"'] & F^e_{*}W_n(R) \arrow[d] \\ R \arrow[r, "\Psi^e_{R, n}"'] & P^e_{R, n} \arrow[ul, phantom, very near start, "\ulcorner"] \end{tikzcd} \] of rings. In other words, $P^e_{R, n} \cong F^e_{*}W_n(R) \otimes_{W_n(R)} R$. The canonical $R$-algebra structure on $P^e_{R, n}$ is given by the base map $\Psi^e_{R, n}: R \rightarrow P^e_{R, n}$ defined as $r \mapsto \overline{F^e_{*} \left[ r^{p^e} \right]}$. When $R$ is $F$-finite and Noetherian, $F^e: W_n(R) \rightarrow F^e_{*}W_n(R)$ is module-finite (Lemma~\ref{Wittringfiniteness}), so $P^e_{R, n}$ is a finite $R$-algebra.

We first prove that $P^e_{R, n}$ is a finite free $R$-module when $R$ is an $F$-finite regular local ring.

\begin{prop}\label{PfreewhenRregular}
    Let $(R, \m, k)$ be an $F$-finite regular local ring of characteristic $p$ and dimension $d$. Write $[k:k^p] = p^{\gamma}$. For every $n, e \geq 1$, the $R$-module $P^e_{R, n}$ is free of rank $p^{(e+n-1)(d+\gamma)}$.
\end{prop}
\begin{proof}
    For each $j \geq 0$, define $B_{R, j} := \operatorname{Coker}(W_j(R) \rightarrow F_{*}W_j(R))$. This is naturally an $R$-module. Indeed, for each $j \geq 1$, $\alpha \in W_{j-1}(R)$, and $\beta \in W_j(R)$, we have \[ V(\alpha)F_{*}\beta = F_{*}(F(V(\alpha))\beta) = F_{*}(F(V(\alpha\beta))) \in \operatorname{Im}(W_j(R) \rightarrow F_{*}W_j(R)), \] and therefore $B_{R, j}$ is annihilated by $VW_{j-1}(R) = \operatorname{Ker}(\mathbf{R}^{j-1})$.
    
    For each $j \geq 1$, we have a commutative diagram \[ \begin{tikzcd} 0 \arrow[r] & F_{*}W_{j-1}(R) \arrow[r, "V"] \arrow[d, "F_{*}F"'] & W_j(R) \arrow[r, "\mathbf{R}^{j-1}"] \arrow[d, "F"] & R \arrow[r] \arrow[d, "F"] & 0 \\ 0 \arrow[r] & F_{*}^2W_{j-1}(R) \arrow[r, "F_{*}V"'] & F_{*}W_j(R) \arrow[r, "F_{*}\mathbf{R}^{j-1}"'] & F_{*}R \arrow[r] & 0 \end{tikzcd} \] of $W_j(R)$-modules. The rows are exact by \eqref{WittringSES} and the right vertical map $F: R \rightarrow F_{*}R$ is injective as $R$ is regular. So, the snake lemma yields the short exact sequence \begin{equation}\label{SESonB1} 0 \rightarrow F_{*}B_{R, j-1} \rightarrow B_{R, j} \rightarrow B_{R, 1} \rightarrow 0 \end{equation} of $R$-modules.
    
    Consider another commutative diagram \[ \begin{tikzcd} 0 \arrow[r] & F^e_{*}W_{n-1}(R) \arrow[r, "\mathrm{id}"] \arrow[d, "F^e_{*}F"'] & F^e_{*}W_{n-1}(R) \arrow[r] \arrow[d, "F^e_{*}p"] & 0 \arrow[r] \arrow[d] & 0 \\ 0 \arrow[r] & F^{e+1}_{*}W_{n-1}(R) \arrow[r, "F^e_{*}V"'] & F^e_{*}W_n(R) \arrow[r, "F^e_{*}\mathbf{R}^{n-1}"'] & F^e_{*}R \arrow[r] & 0 \end{tikzcd} \] of $W_n(R)$-modules with exact rows. Here the middle map $p: W_{n-1}(R) \rightarrow W_n(R)$ is defined by $\alpha \mapsto p\widetilde{\alpha}$, where $\widetilde{\alpha} \in W_n(R)$ is any lift of $\alpha \in W_{n-1}(R)$. Again, snake lemma yields a short exact sequence \begin{equation}\label{SESonB2} 0 \rightarrow F^e_{*}B_{R, n-1} \rightarrow P^e_{R, n} \rightarrow F^e_{*}R \rightarrow 0 \end{equation} of $R$-modules.
    
    Recall the well-known fact that $F^a_{*}R$ is finite free of rank $p^{a(d+\gamma)}$ for every $a \geq 0$. Since $F_{*}1 \notin \m F_{*}R$ and $\operatorname{Im}(R \rightarrow F_{*}R) = R \cdot F_{*}1$, the $R$-module $B_{R, 1} = \operatorname{Coker}(R \rightarrow F_{*}R)$ is finite free of rank $p^{d+\gamma} - 1$. Inducting on $j$ using \eqref{SESonB1}, we conclude that the $R$-module $B_{R, j}$ is finite free of rank $p^{j(d+\gamma)} - 1$ for each $j \geq 1$ since \[ p^{d+\gamma}(p^{(j-1)(d+\gamma)} - 1) + (p^{d+\gamma} - 1) = p^{j(d+\gamma)} - 1. \]
    
    Finally, by \eqref{SESonB2}, we conclude that the $R$-module $P^e_{R, n}$ is finite free of rank \[ p^{e(d+\gamma)}(p^{(n-1)(d+\gamma)} - 1) + p^{e(d+\gamma)} = p^{(e+n-1)(d+\gamma)}. \]
\end{proof}

We also note an observation which motivates the crucial idea of the proof of the main theorem.

\begin{remark}\label{importantobservation}
    Let $k$ be an $F$-finite field of characteristic $p$ with $[k:k^p] = p^{\gamma}$, and let $n \geq 1$. Set $R = k[[X_1, \ldots, X_d]]$. The ring $R$ is $F$-finite, Noetherian, and complete local, so by Lemmas~\ref{WittringisNoetherian} and \ref{WittringCompletion} the ring $W_n(R)$ is also Noetherian and complete local. It follows that $\overline{W}_n(R)$ is a Noetherian complete local ring, as it is a quotient of $W_n(R)$. Since $\overline{W}_n(R)$ has characteristic $p$, by Cohen structure theorem we can choose a coefficient field $k \hookrightarrow \overline{W}_n(R)$.
    
    Next, consider the Noether--Cohen normalization of $\overline{W}_n(R)$ given by \begin{equation}\label{importantobservationmap} k[[t_1, \ldots, t_d]] \rightarrow \overline{W}_n(R) \qquad \left ( t_i \mapsto \overline{[X_i]} \right ). \end{equation} This is flat by miracle flatness (\cite[Tag 00R4]{StacksProject}). Indeed, $\overline{W}_n(R)$ is Cohen-Macaulay by Proposition~\ref{PfreewhenRregular}, as the underlying ring of $P^e_{R, n}$ is $\overline{W}_n(R)$. It follows that \eqref{importantobservationmap} is finite free, and for each $g \geq 1$ the maps \begin{equation}\label{basechangeofimportantobservationmap} k[t_1, \ldots, t_d] / \left ( t_1^g, \ldots, t_d^g \right ) \rightarrow \overline{W}_n(R) / \left ( \overline{[X_1^g]}, \ldots, \overline{[X_d^g]} \right ) \qquad \left (t_i \mapsto \overline{[X_i]} \right ) \end{equation} obtained by base changing \eqref{importantobservationmap} are also finite free.
\end{remark}

The following main theorem is an analogue and generalization of Kunz's theorem using the Witt Frobenius.

\begin{thm}\label{thm:main}
    Let $R$ be an $F$-finite Noetherian ring of characteristic $p$ and dimension $d$, and let $n \geq 1$. The following are equivalent:
    \begin{enumerate}
        \item $R$ is regular;
        \item $P^e_{R, n}$ is a flat $R$-module for every $e \geq 1$;
        \item $P^e_{R, n}$ is a flat $R$-module for some $e \geq 1$.
    \end{enumerate}
\end{thm}

\begin{proof}
    We first outline the strategy of the proof. After reducing to the case where $R$ is complete local, the only nontrivial implication is $(3) \Rightarrow (1)$. Fix $e \geq 1$ such that $P^e_{R, n}$ is a flat $R$-module. We choose compatible coefficient fields in $\overline{W}_n(R)$ and $R$, and write $R \cong k[[X_1, \ldots, X_v]] / I$ where $v = \operatorname{dim}_k \m/\m^2$. Then, we prove $I = (0)$ by showing $I \subseteq \left ( X_1^{p^{ef}}, \cdots, X_v^{p^{ef}} \right )$ for every $f \geq 0$ by induction on $f$. This is done by using the induction hypothesis to prove that a map analogous to \eqref{basechangeofimportantobservationmap} is finite free and then examining the consequences of this fact.
    
    \setcounter{step}{0}
    
    \begin{step}
        Reduction to the complete local case.
    \end{step}
    
    For each $e \geq 1$ and $\fp \in \operatorname{Spec}(R)$, consider the commutative cube \[ \begin{tikzcd}[row sep=0.8em, column sep=2.0em] & W_n(R) \arrow[rr, "F^e"] \arrow[dl, "\mathbf{R}^{n-1}"'] \arrow[dd] && F^e_{*}W_n(R) \arrow[dl] \arrow[dd] \\ R \arrow[rr,"\Psi^e_{R,n}"', near end, crossing over] \arrow[dd] && P^e_{R, n} \\ & W_n(R_{\fp}) \arrow[rr, "F^e", near end] \arrow[dl, "\mathbf{R}^{n-1}"', near start] && F^e_{*}W_n(R_{\fp}) \arrow[dl] \\ R_{\fp} \arrow[rr, "\Psi^e_{R_{\fp}, n}"'] && P^e_{R_{\fp}, n} \arrow [from=uu, crossing over] \end{tikzcd} \] of rings, where all vertical maps are induced by $R \rightarrow R_{\fp}$. The back face is a pushout square since $W_n(R) \rightarrow W_n(R_{\fp})$ is a localization map with respect to the multiplicatively closed subset $\left \{ [s] \mid s \in R \backslash \fp \right \}$ by Lemma~\ref{WittringLocalization}, and $F^e([s]) = [s]^{p^e}$ for each $s \in R \backslash \fp$. The left face is a pushout because localizing the ring map $\mathbf{R}^{n-1}: W_n(R) \rightarrow R$ at $\fp_n$ gives $\mathbf{R}^{n-1}: W_n(R_{\fp}) \rightarrow R_{\fp}$. The right face is a pushout because both maps $F^e_{*}W_n(R) \rightarrow P^e_{R, n}$ and $F^e_{*}W_n(R_{\fp}) \rightarrow P^e_{R_{\fp}, n}$ are quotient maps with respect to principal ideals generated by $p$. Therefore, the front face is also a pushout, and we have a canonical isomorphism \begin{equation}\label{Pwithlocalization} (P^e_{R, n})_{\fp} \cong P^e_{R_{\fp}, n}. \end{equation} This implies that flatness of the $R$-module $P^e_{R,n}$ is a local property on $R$. Since regularity is also a local property, we reduce to the case where $(R, \m, k)$ is local.
    
    Let $\widehat{R}$ be the $\m$-adic completion of $R$. Similarly, consider the commutative cube \[ \begin{tikzcd}[row sep=0.7em, column sep=2.0em] & W_n(R) \arrow[rr, "F^e"] \arrow[dl, "\mathbf{R}^{n-1}"'] \arrow[dd] && F^e_{*}W_n(R) \arrow[dl] \arrow[dd] \\ R \arrow[rr,"\Psi^e_{R,n}"', near end, crossing over] \arrow[dd] && P^e_{R, n} \\ & W_n(\widehat{R}) \arrow[rr, "F^e", near end] \arrow[dl, "\mathbf{R}^{n-1}"', near start] && F^e_{*}W_n(\widehat{R}) \arrow[dl] \\ \widehat{R} \arrow[rr, "\Psi^e_{\widehat{R}, n}"'] && P^e_{\widehat{R}, n} \arrow [from=uu, crossing over] \end{tikzcd} \] of rings, where all vertical maps are induced by $R \rightarrow \widehat{R}$. The back face is a pushout square by Lemma~\ref{WittringCompletionforF-finiteNoetherian}. The left face is a pushout because the $\m_n$-adic completion of $\mathbf{R}^{n-1}: W_n(R) \rightarrow R$ can be identified with $\mathbf{R}^{n-1}: W_n(\widehat{R}) \rightarrow \widehat{R}$. The right face is a pushout because both maps $F^e_{*}W_n(R) \rightarrow P^e_{R, n}$ and $F^e_{*}W_n(\widehat{R}) \rightarrow P^e_{\widehat{R}, n}$ are quotients maps with respect to principal ideals generated by $p$. Therefore, the front face is also a pushout, and we have a canonical isomorphism \[ P^e_{R, n} \otimes_R \widehat{R} \cong P^e_{\widehat{R}, n}. \] Since $R \rightarrow \widehat{R}$ is faithfully flat, $P^e_{R, n}$ is a flat $R$-module if and only if $P^e_{\hat{R}, n}$ is a flat $\widehat{R}$-module. Moreover, $R$ is regular if and only if $\widehat{R}$ is regular. It therefore suffices to consider the case where $(R, \m, k)$ is complete local.
    
    The implication $(1) \Rightarrow (2)$ is immediate from Proposition~\ref{PfreewhenRregular}. $(2) \Rightarrow (3)$ is trivial. It remains to prove $(3) \Rightarrow (1)$.
    
    \begin{step}
        If \emph{(3)} holds, $R$ is reduced and $P^e_{R, n}$ is free of rank $p^{(e+n-1)(d+\gamma)}$.
    \end{step}
    
    Suppose $(R, \m, k)$ is an $F$-finite complete Noetherian local ring, and $P^e_{R, n}$ is a flat $R$-module for some fixed $e \geq 1$. Let $\operatorname{dim}(R) = d$ and write $p^{\gamma} = [k:k^p]$. We assume $\m \neq (0)$, as otherwise $R$ is a field and so regular. If $n = 1$, the implication is immediate by Kunz's theorem, so we also assume $n \geq 2$.
    
    Since $\Psi^e_{R, n}: R \rightarrow F^e_{*}\overline{W}_n(R)$ is faithfully flat, it is injective. Hence, if $r \in R$ satisfies $r^{p^e} = 0$, then $r = 0$. It follows that $R$ is reduced.
    
    Next, we claim that $P^e_{R, n}$ is a finite free $R$-module of rank $p^{(e+n-1)(d+\gamma)}$. Since $P^e_{R, n}$ is finite and flat, it is free. Choose a minimal prime ideal $\fp \in \operatorname{Spec}(R)$ such that $\operatorname{dim}(R/\fp) = d$. Since $R$ is reduced, $R_{\fp}$ is a field, and $[R_{\fp}:R_{\fp}^p] = p^{d+\gamma}$ by Lemma~\ref{Frobeniusdegreeonfields}. So, by \eqref{Pwithlocalization}, \[ \text{rank}_R(P^e_{R, n}) = \text{rank}_{R_{\fp}}(P^e_{R_{\fp}, n}) = p^{(e+n-1)(d+\gamma)} \] where we used Proposition~\ref{PfreewhenRregular} in the last equality.

    \begin{step}
        Choice of compatible coefficient fields on $\overline{W}_n(R)$ and $R$.
    \end{step}
    
    We fix compatible $k$-algebra structures on $\overline{W}_n(R)$ and $R$. By Lemmas~\ref{WittringisNoetherian} and \ref{WittringCompletion}, $W_n(R)$ is a Noetherian complete local ring, and so its quotient $\overline{W}_n(R)$ is also a Noetherian complete local ring. Since $\overline{W}_n(R)$ has characteristic $p$, by Cohen structure theorem we can choose a coefficient field $k \hookrightarrow \overline{W}_n(R)$ such that the composition with $\overline{W}_n(R) \rightarrow k$ is the identity on $k$. Also equip $R$ with the $k$-algebra structure induced by the composition $k \rightarrow \overline{W}_n(R) \rightarrow R$.

    \begin{step}
        Length calculations on some local $k$-algebras.
    \end{step}
    
    Fix a minimal set of generators $x_1, \ldots, x_v$ of $\m$. There is a surjection of $k$-algebras $k[[X_1, \ldots, X_v]] \twoheadrightarrow R$ defined by sending $X_i \mapsto x_i$, and we have an identification $R \cong k[[X_1, \ldots, X_v]] / I$ for some ideal $I \subseteq k[[X_1, \ldots, X_v]]$.
    
    We proceed to define the local $k$-algebras that are necessary to construct a map analogous to \eqref{basechangeofimportantobservationmap}, and then calculate certain lengths that will be used to prove the map is finite free. Denote \[ C_t := R/(x_1^t, \ldots, x_v^t), \qquad D_t := \overline{W}_n(R)/\left ( \overline{[x_1^t]}, \ldots, \overline{[x_v^t]} \right ) \] for each $t \geq 1$.
    
    We first calculate $h := \operatorname{dim}_k D_1 = \ell_{\overline{W}_n(R)}(D_1)$, where equality holds by Lemma~\ref{lengthlemma1}. A base change of $\Psi^e_{R, n}: R \rightarrow P^e_{R, n}$ gives a finite free ring map \begin{equation}\label{basechangefordimcal} k = C_1 \rightarrow F^e_{*}D_{p^e} \end{equation} of rank $p^{(e+n-1)(d+\gamma)}$. This map induces a map of residue fields $k \rightarrow F^e_{*}k$, which has degree $p^{e\gamma}$. Also, $x_1, \ldots, x_v$ are Lech-independent in $R$, so $\overline{[x_1^{p^e}]}, \ldots, \overline{[x_v^{p^e}]}$ are Lech-independent in $\overline{W}_n(R)$ by applying Lemma~\ref{Lechlemma3} to the flat ring map $\Psi^e_{R, n}$. Therefore, \begin{equation}\label{hcalculation} \begin{aligned} h &= p^{-ev} \ell_{\overline{W}_n(R)}(D_{p^e}) = p^{-ev} \ell(D_{p^e}) = p^{-ev} \ell(F^e_{*}D_{p^e}) \\ &= p^{-ev - e\gamma} \ell_k(F^e_{*}D_{p^e}) = p^{(e+n-1)(d+\gamma) - ev - e\gamma}. \end{aligned} \end{equation} The first equality is obtained by repeatedly using Lemmas~\ref{Lechlemma1} and \ref{Lechlemma2}, and the fourth equality by applying Lemma~\ref{lengthlemma2} to the ring map \eqref{basechangefordimcal}.
    
    The following claim will be used later in the proof.
    \begin{claim}\label{hlargerthanone}
        We have $h > 1$.
    \end{claim}
    \begin{claimproof}
        Suppose $h = 1$. Since $\ell_{\overline{W}_n(R)}(D_1) = 1$, we have $(p, [x_1], \ldots, [x_v]) = \m_n$ as ideals of $W_n(R)$. Pick $b \in \m \backslash \m^2$, and write \[ V[b] = p \cdot \alpha + \sum_{i=1}^v [x_i] \cdot \beta_i \] for some $\alpha, \beta_i \in W_n(R)$. Denote the zeroth coordinate of $\alpha$ as $a$, and the first two coordinates of $\beta_i$ as $c_i, d_i$. Comparing the first coordinates of the above equation, \[ b = a^p + \sum_{i=1}^v x_i^pd_i + C(x_1c_1, \ldots, x_vc_v) \] where $C$ is the homogeneous polynomial of degree $p$ appearing in \eqref{Teichmullersum}. Thus $b - a^p \in \m^p$. Since $b \in \m$, it follows that $a \in \m$, and hence $b \in \m^p \subseteq \m^2$. This is a contradiction, and the assertion holds.
    \end{claimproof}

    \begin{step}
        Construction of a finite free ring map using induction hypothesis.
    \end{step}
    
    As mentioned above, we show $I = (0)$ by proving that $I \subseteq \left ( X_1^{p^{fe}}, \ldots, X_v^{p^{fe}} \right )$ for all $f \geq 0$, using induction on $f$. This is clear when $f = 0$. Suppose the assertion holds for some $f \geq 0$.
    
    Consider the finite local $k$-algebra $A := k[t_1, \ldots, t_v] / \left ( t_1^{p^{(f+1)e}}, \ldots, t_v^{p^{(f+1)e}} \right )$ and the local homomorphism \begin{equation}\label{phi} \phi: A \rightarrow D_{p^{(f+1)e}} \qquad \left ( t_i \mapsto \overline{[x_i]} \right ) \end{equation} of local $k$-algebras. We prove the following claim by using the induction hypothesis.
    \begin{claim}\label{finitefreerankhclaim}
        The map $\phi$ is finite free of rank $h$.
    \end{claim}
    \begin{claimproof}
        Since $\mu_{A}(D_{p^{(f+1)e}}) = \operatorname{dim}_k D_1 = h$ by Nakayama's lemma, there exists a surjection of $A$-modules $A^{\oplus h} \twoheadrightarrow D_{p^{(f+1)e}}$. We calculate the $k$-dimension of both sides. First, \begin{equation}\label{lefthandsidedimension} \operatorname{dim}_k A^{\oplus h} = hp^{(f+1)ev} = p^{(e+n-1)(d+\gamma) - e\gamma + fev} \end{equation} by \eqref{hcalculation}. To calculate $\operatorname{dim}_k D_{p^{(f+1)e}}$, note that a base change of $\Psi^e_{R, n}: R \rightarrow P^e_{R, n}$ gives a finite free ring map \[ C_{p^{fe}} \rightarrow F^e_{*}D_{p^{(f+1)e}} \] of rank $p^{(e+n-1)(d+\gamma)}$. This map induces a map of residue fields $k \rightarrow F^e_{*}k$, which has degree $p^{e\gamma}$. Also, since $I \subseteq \left ( X_1^{p^{fe}}, \ldots, X_v^{p^{fe}} \right )$ by induction hypothesis, \[ C_{p^{fe}} = R/\left ( x_1^{p^{fe}}, \ldots, x_v^{p^{fe}} \right ) \cong k[[X_1, \ldots, X_v]] /\left ( X_1^{p^{fe}}, \ldots, X_v^{p^{fe}} \right ) \] and so $\ell(C_{p^{fe}}) = p^{fev}$. Hence, \begin{equation}\label{righthandsidedimension} \begin{aligned}\operatorname{dim}_k D_{p^{(f+1)e}} &= \ell(D_{p^{(f+1)e}}) = \ell(F^e_{*}D_{p^{(f+1)e}}) = p^{-e\gamma}\ell_{C_{p^{fe}}}(F^e_{*}D_{p^{(f+1)e}}) \\ &= p^{(e+n-1)(d+\gamma) - e\gamma}\ell(C_{p^{fe}}) = p^{(e+n-1)(d+\gamma) - e\gamma + fev}. \end{aligned} \end{equation} By \eqref{lefthandsidedimension} and \eqref{righthandsidedimension}, $\operatorname{dim}_k A^{\oplus h} = \operatorname{dim}_k D_{p^{(f+1)e}}$. The surjection $A^{\oplus h} \twoheadrightarrow D_{p^{(f+1)e}}$ is therefore an isomorphism, and $D_{p^{(f+1)e}}$ is a finite free $A$-module of rank $h$.
    \end{claimproof}

    \begin{step}
        Completing the induction step and the proof that $R$ is regular.
    \end{step}
    
    Recall that we need to prove $I \subseteq \left ( X_1^{p^{(f+1)e}}, \ldots, X_v^{p^{(f+1)e}} \right )$ in order to complete the induction step. Let $J$ be the kernel of the composition of ring maps $A \xrightarrow{\phi} D_{p^{(f+1)e}} \rightarrow C_{p^{(f+1)e}}$, where the second map is the natural quotient. Identifying \[ C_{p^{(f+1)e}} \cong k[[X_1, \ldots, X_v]]/I + \left ( X_1^{p^{(f+1)e}}, \ldots, X_v^{p^{(f+1)e}} \right ), \] the composition map is a $k$-algebra homomorphism \[ k[t_1, \ldots, t_v]/\left ( t_1^{p^{(f+1)e}}, \ldots, t_v^{p^{(f+1)e}} \right ) \rightarrow k[[X_1, \ldots, X_v]]/I + \left ( X_1^{p^{(f+1)e}}, \ldots, X_v^{p^{(f+1)e}} \right ) \] which sends $t_i \mapsto X_i$. Thus the composition map is surjective, and the assertion $I \subseteq \left ( X_1^{p^{(f+1)e}}, \ldots, X_v^{p^{(f+1)e}} \right )$ is equivalent to $J = (0)$. It therefore suffices to prove $J = (0)$ to finish the induction.

    Next, set $K := \operatorname{Ker}(D_{p^{(f+1)e}} \rightarrow C_{p^{(f+1)e}})$. The ideal $K \subseteq D_{p^{(f+1)e}}$ satisfies $K^2 = (0)$, as every element of $K$ can be expressed as $\overline{V(\alpha)}$ for some $\alpha \in W_{n-1}(R)$, and \[ \overline{V(\alpha)} \cdot \overline{V(\beta)} = \overline{V^2F(\alpha\beta)} = p \cdot \overline{V(\alpha\beta)} = 0 \in D_{p^{(f+1)e}}. \]

    By Claims~\ref{hlargerthanone} and \ref{finitefreerankhclaim}, $D_{p^{(f+1)e}}$ is a finite free $A$-module of rank $h > 1$. Choose an $A$-basis $b_1, b_2, \ldots, b_h$ of $D_{p^{(f+1)e}}$ such that $b_1 = 1$ and $b_i \in K$ for $2 \leq i \leq h$. This is possible by extending $b_1 = 1$ to an $A$-basis and then subtracting suitable multiples of $b_1$ from other basis elements. With respect to the $A$-basis $b_1, \ldots, b_h$, the $A$-submodule $K \subseteq D_{p^{(f+1)e}}$ is identified as $Jb_1 \oplus Ab_2 \oplus \cdots \oplus Ab_h$.
    
    For any $q \in J$, both $\phi(q) = q \cdot b_1$ and $b_2$ are in $K$. Since $K^2 = (0)$, we have $qb_2 = \phi(q)b_2 = 0 \in D_{p^{(f+1)e}}$, and therefore $q = 0$. This proves $J = (0)$, and the induction is complete.

    Since $I \subseteq \left ( X_1^{p^{fe}}, \ldots, X_v^{p^{fe}} \right )$ for all $f \geq 0$, it follows that $I = (0)$. Thus $R \cong k[[X_1, \ldots, X_v]]$ is regular.
\end{proof}

\begin{remark}\label{easyproof}
    The $(3) \Rightarrow (1)$ implication in Theorem~\ref{thm:main} has a more straightforward proof when $e \geq 2$. A special case of \cite[Theorem~1.1]{AvramovHochsterIyengarYao2012} states that a Noetherian local ring $R$ of characteristic $p$ is regular if there exist a nonzero finite $R$-module $M$ and $f \geq 1$ such that $F^f_{*}M$ is flat as an $R$-module. Since $P^e_{R, n} = F^{e-1}_{*}P^1_{R, n}$, the implication follows by taking $M = P^1_{R, n}$ and $f = e-1$. This argument doesn't apply when $e = 1$.
\end{remark}

\begin{remark}\label{regularimpliesquasi2}
    We check that flatness of $P^e_{R, n}$ directly implies that $R$ is $n$-quasi-$F^e$-split when $R$ is local. For $e = 1$, this was done in Remark~\ref{regularimpliesquasi1}. For $e \geq 2$, let $\Phi^e_{R, n}: R \rightarrow Q^e_{R, n}$ be the map appearing in the pushout square \[ \begin{tikzcd} W_n(R) \arrow[r, "F^e"] \arrow[d, "\mathbf{R}^{n-1}"'] & F^e_{*}W_n(R) \arrow[d] \\ R \arrow[r, "\Phi^e_{R, n}"'] & Q^e_{R, n} \arrow[ul, phantom, very near start, "\ulcorner"] \end{tikzcd} \] of $W_n(R)$-modules. Recall that an $F$-finite Noetherian normal local domain $R$ is $n$-quasi-$F^e$-split if \[ \left ( \Phi^e_{R, n} \right )^{*}: \operatorname{Hom}_{W_n(R)}\left ( Q^e_{R, n}, W_n\omega_R(-K_R) \right ) \rightarrow \operatorname{Hom}_{W_n(R)}\left ( R, W_n\omega_R(-K_R) \right ) = R \] is surjective, where $K_R$ is a choice of canonical divisor of $R$ and $W_n\omega_R(-K_R)$ is the $(-K_R)$-twist of the canonical module $W_n\omega_R$ of $W_n(R)$ (\cite[Section~2]{TanakaWitaszekYobuko2024}). The map fits into the commutative diagram \[ \begin{tikzcd} \operatorname{Hom}_R(P^e_{R,n},R) \arrow[r, "\cong"] \arrow[rd, "\operatorname{ev}_{\overline{F^e_{*}[1]}}"'] & \operatorname{Hom}_{W_n(R)}(Q^e_{R,n},R) \arrow[r, hook] \arrow[d, "\operatorname{ev}_{\overline{F^e_{*}[1]}}"] & \operatorname{Hom}_{W_n(R)} \left(Q^e_{R,n},W_n\omega_R(-K_R)\right) \arrow[ld, "\left ( \Phi^e_{R, n} \right )^{*}"] \\ & R & \end{tikzcd} \] as $P^e_{R, n} = Q^e_{R, n} \otimes_{W_n(R)} R$. If $P^e_{R, n}$ is a free $R$-module, then $\operatorname{ev}_{\overline{F^e_{*}[1]}}: \operatorname{Hom}_R\left ( P^e_{R, n}, R \right ) \rightarrow R$ is surjective since $\overline{F^e_{*}[1]} \notin \m P^e_{R, n}$. Therefore $\left ( \Phi^e_{R, n} \right )^{*}$ is surjective. We also remark that one might be tempted to use the condition that $\operatorname{ev}_{F^e_{*}[1]}: \operatorname{Hom}_R\left ( P^e_{R, n}, R \right ) \rightarrow R$ is surjective as a singularity notion, but for $e \geq 2$ it is equivalent to $R$ being $F$-split (\cite[Proposition~3.8]{TanakaWitaszekYobuko2024}).
\end{remark}

\subsection{Regularity via lengths}

The following theorem is a corresponding result to Theorem~\ref{thm:main} using lengths, and generalizes \cite[Theorem~3.3]{Kunz1969}.

\begin{thm}\label{thm:length}
    Let $(R, \m, k)$ be a Noetherian local ring of characteristic $p$ and dimension $d$ such that $k$ is $F$-finite, and let $n \geq 1$. For each $e \geq 1$, \begin{equation}\label{maininequality} \ell\!\left( W_n(R)/\m_n^{[p^e]} \right) \geq [k:k^p]^{\,n-1}p^{(e+n-1)d}. \end{equation} Moreover, the following are equivalent:
    \begin{enumerate}
        \item $R$ is regular;
        \item Equality holds for every $e \geq 1$;
        \item Equality holds for some $e \geq 1$.
    \end{enumerate}
\end{thm}
\begin{proof}
    By Lemma~\ref{reductiontooltoF-finitecase}, replacing $(R, \m, k)$ with its completion $(\widehat{R}, \widehat{\m}, k)$ preserves the length on the left-hand side of \eqref{maininequality}. Indeed, since $\m_nW_n(\widehat{R}) = \widehat{\m}_n$ by Lemma~\ref{reductiontooltoF-finitecase}, we have $\m_n^{[p^e]}W_n(\widehat{R}) = \widehat{\m}_n^{[p^e]}$ for each $e \geq 1$. Also, $R$ is regular if and only if $\widehat{R}$ is regular. Thus we may assume $R$ is complete. By Cohen structure theorem, $R$ is isomorphic to a quotient of a formal power series ring over $k$ with finitely many variables, so $R$ is $F$-finite.

    Let $[k:k^p] = p^{\gamma}$. By Lemma~\ref{lengthlemma2}, \begin{equation}\label{equalities} \begin{aligned} \ell\!\left( W_n(R)/\m_n^{[p^e]} \right) &= p^{-e\gamma}\ell_{W_n(R)}(F^e_{*}W_n(R)/\m_n F^e_{*}W_n(R)) \\ &= p^{-e\gamma}\operatorname{dim}_k(F^e_{*}W_n(R)/\m_n F^e_{*}W_n(R)) \\ &= p^{-e\gamma}\mu_{W_n(R)}(F^e_{*}W_n(R)) = p^{-e\gamma}\mu_R(P^e_{R, n}). \end{aligned} \end{equation}
    
    If $R$ is regular, $\mu_R(P^e_{R, n}) = p^{(e+n-1)(d+\gamma)}$ by Proposition~\ref{PfreewhenRregular}. This proves $(1) \Rightarrow (2)$, and $(2) \Rightarrow (3)$ is trivial.

    We first prove the inequality \eqref{maininequality} and the implication $(3) \Rightarrow (1)$ in the case $R$ is a domain. Let $K := \operatorname{Frac}(R)$. By Lemma~\ref{Frobeniusdegreeonfields}, $[K:K^p] = p^{d+\gamma}$. Thus, by \eqref{Pwithlocalization}, we have \[ \mu_R(P^e_{R, n}) \geq \mu_K(P^e_{K, n}) = p^{(e+n-1)(d+\gamma)} \] and the inequality \eqref{maininequality} follows from \eqref{equalities}.
    
    Suppose equality in \eqref{maininequality} holds for some $e \geq 1$. Then $\mu_R(P^e_{R, n}) = p^{(e+n-1)(d+\gamma)}$, so there exists a surjection \[ R^{p^{(e+n-1)(d+\gamma)}} \twoheadrightarrow P^e_{R, n} \] of $R$-modules. Since both sides have the same generic rank $p^{(e+n-1)(d+\gamma)}$, the kernel is zero and the surjection is an isomorphism. So $P^e_{R, n}$ is finite free, and Theorem~\ref{thm:main} implies that $R$ is regular.

    Finally, we prove the inequality \eqref{maininequality} and $(3) \Rightarrow (1)$ for general $R$. Choose a minimal prime ideal $\fp \in \operatorname{Spec}(R)$ such that $\operatorname{dim}(R/\fp) = d$. The surjection $W_n(R) \twoheadrightarrow W_n(R/\fp)$ induces a surjection \[ W_n(R)/\m_n^{[p^e]} \twoheadrightarrow W_n(R/\fp)/\overline{\m}_n^{[p^e]} \] of rings, so \begin{equation}\label{finalinequality} \ell\!\left (W_n(R)/\m_n^{[p^e]} \right ) \geq \ell\!\left (W_n(R/\fp)/\overline{\m}_n^{[p^e]} \right ) \geq p^{(n-1)\gamma}p^{(e+n-1)d} \end{equation} by the domain case.
    
    If equality in \eqref{maininequality} holds for some $e \geq 1$, both inequalities in \eqref{finalinequality} must be equalities. The first equality implies that $W_n(R)/\m_n^{[p^e]} \twoheadrightarrow W_n(R/\fp)/\overline{\m}_n^{[p^e]}$ is an isomorphism, and the second equality implies that $R/\fp$ is regular by the domain case. In particular, $W_n(\fp) \subseteq \m_n^{[p^e]}$. Taking images via $\mathbf{R}^{n-1}: W_n(R) \rightarrow R$, we have $\fp \subseteq \m^{[p^e]} \subseteq \m^2$. Therefore, \[ \operatorname{dim}_k \m/\m^2 = \operatorname{dim}_k \m/\m^2 + \fp = \operatorname{dim} R/\fp = d \] where we used that $R/\fp$ is regular in the second equality. Hence $R$ is regular.
\end{proof}

\begin{remark}
    For an $F$-finite regular local ring $(R, \m, k)$, a minimal set of generators of the $W_n(R)$-module $F^e_{*}W_n(R)$ and an $R$-basis of $P^e_{R, n}$ can be explicitly constructed. Write $[k:k^p] = p^{\gamma}$, and fix a $p$-basis $\left \{ c_1, \ldots, c_{d+\gamma} \right \}$ of $R$, that is, the elements $c_1^{a_1} \cdots c_{d+\gamma}^{a_{d+\gamma}}$ with $0 \leq a_j < p$ form an $R^p$-basis of $R$.\footnote{For existence of $p$-basis of $R$, see, for example, \cite[Corollary~3.2]{KimuraNiitsuma1980}.} For each $0 \leq i \leq n-1$, define a subset $S_i \subseteq F^e_{*}W_n(R)$ as \[ S_i := \begin{cases} \left \{ F^e_{*}\left [ c_1^{a_1} \cdots c_{d+\gamma}^{a_{d+\gamma}} \right ] \; \mid \; 0 \leq a_j < p^e \right \} & (i = 0), \\ \left \{ F^e_{*}V^i \! \left [ c_1^{a_1} \cdots c_{d+\gamma}^{a_{d+\gamma}} \right ] \; \mid \; 0 \leq a_j < p^{e+i}, \; \exists j: p \nmid a_j \right \} & (1 \leq i \leq n-1). \end{cases} \] Then, $S := \cup_{i=0}^{n-1} S_i$ is a minimal set of generators of the $W_n(R)$-module $F^e_{*}W_n(R)$, and the images of its elements form an $R$-basis of $P^e_{R, n}$.
    
    Indeed, let $M$ be the $W_n(R)$-submodule of $F^e_{*}W_n(R)$ generated by $S$. To show $M = F^e_{*}W_n(R)$, it suffices to prove that for each $0 \leq i \leq n-1$ and $r \in R$, there exists an element in $M$ whose first $i$ coordinates are zero and $i$th coordinate is $r$. Using the identity \[ V^{m+\ell} \left [ c_1^{p^{\ell}\alpha_1} \cdots c_{d+\gamma}^{p^{\ell}\alpha_{d+\gamma}} \right ] = p^{\ell} \cdot V^m \left [ c_1^{\alpha_1} \cdots c_{d+\gamma}^{\alpha_{d+\gamma}} \right ], \] one checks that $F^e_{*}V^i\left [ c_1^{a_1} \cdots c_{d+\gamma}^{a_{d+\gamma}} \right ] \in M$ for all $0 \leq a_j < p^{e+i}$. Also, $r \in R$ can be expressed as an $R^{p^{e+i}}$-linear combination of $c_1^{a_1} \cdots c_{d+\gamma}^{a_{d+\gamma}}$ with $0 \leq a_j < p^{e+i}$. Therefore, a suitable sum of elements of the form \[ [b] \cdot F^e_{*}V^i\left [ c_1^{a_1} \cdots c_{d+\gamma}^{a_{d+\gamma}} \right ] = F^e_{*}V^i\left [ b^{p^{e+i}}c_1^{a_1} \cdots c_{d+\gamma}^{a_{d+\gamma}} \right ] \qquad (0 \leq a_j < p^{e+i}) \] has $i$th coordinate $r$ and all preceding coordinates zero. This proves $M = F^e_{*}W_n(R)$.

    By Proposition~\ref{PfreewhenRregular} and \eqref{equalities}, $\mu_{W_n(R)}(F^e_{*}W_n(R)) = p^{(e+n-1)(d+\gamma)}$. Since \[ |S| = \sum_{i=0}^{n-1} |S_i| = p^{e(d+\gamma)} + \sum_{i=1}^{n-1} \left ( p^{(e+i)(d+\gamma)} - p^{(e+i-1)(d+\gamma)} \right ) = p^{(e+n-1)(d+\gamma)}, \] $S$ is indeed a minimal set of generators of $F^e_{*}W_n(R)$. The images of its elements generate the finite free $R$-module $P^e_{R, n}$ of rank $p^{(e+n-1)(d+\gamma)}$, and therefore form an $R$-basis of $P^e_{R, n}$.
\end{remark}

\bibliographystyle{skalpha}
\bibliography{bibliography.bib}

\end{document}